\documentclass[11pt,a4paper,reqno]{amsart}
\usepackage[T1]{fontenc}
\usepackage{lmodern,amssymb,mathtools,microtype}
\usepackage[left=26mm,right=26mm,top=25mm,bottom=25mm,
            headheight=15pt,headsep=9mm,footskip=13mm]{geometry}
\usepackage[unicode,hidelinks,pdfencoding=auto]{hyperref}
\hypersetup{
  pdftitle={Endpoint Curved Kakeya--Brascamp--Lieb Inequalities and Low Regularity},
  pdfauthor={Yuming He and Changbiao Jian},
  pdfsubject={Version 2},
  pdfkeywords={Kakeya, Brascamp--Lieb, Monge--Ampere, optimal transport, convex integration}}
\newtheorem{theorem}{Theorem}[section]
\newtheorem{lemma}[theorem]{Lemma}
\newtheorem{proposition}[theorem]{Proposition}
\newtheorem*{inversefunction}{Quantitative inverse function theorem}
\theoremstyle{remark}
\newtheorem*{remark}{Remark}
\numberwithin{equation}{section}
\DeclareMathOperator{\BL}{BL}
\allowdisplaybreaks[1]
\title[Endpoint curved Kakeya--Brascamp--Lieb inequalities]{Endpoint Curved Kakeya--Brascamp--Lieb\\
Inequalities and Low Regularity}
\author{Yuming He}
\address{Institute of Applied Physics and Computational Mathematics,
Beijing, 100088, PR China}
\email{heyuming25@gscaep.ac.cn}
\author{Changbiao Jian}
\address{School of Mathematics and Statistics, Guangxi Normal University,
Guilin, Guangxi 541004, PR China}
\email{cbjian@mailbox.gxnu.edu.cn}
\date{}

\begin{document}
\begin{abstract}
In this paper, we prove the endpoint curved multilinear Kakeya inequality
conjectured by Tao. More generally, we prove a Kakeya--Brascamp--Lieb
inequality under mild regularity assumptions. The proof uses ideas from
optimal transport and convex analysis. For \(n\geq3\), we construct a
counterexample under first derivative bounds alone.
\end{abstract}
\maketitle

\setlength{\abovedisplayskip}{7pt plus 2pt minus 2pt}
\setlength{\belowdisplayskip}{7pt plus 2pt minus 2pt}
\setlength{\abovedisplayshortskip}{2pt plus 2pt}
\setlength{\belowdisplayshortskip}{4pt plus 2pt minus 1pt}

\section{Introduction}\label{sec:introduction}

The endpoint multilinear Kakeya conjecture was formulated by Bennett,
Carbery and Tao~\cite{BCT} in connection with the Fourier restriction
problem. They established the conjectured estimate up to a
\(\delta^{-\varepsilon}\) loss for any \(\varepsilon>0\), which was
subsequently removed by Guth~\cite{Guth} using the polynomial method.

In the same paper, Bennett, Carbery and Tao~\cite[Theorem~6.5]{BCT}
also obtained a variable-coefficient analogue of their multilinear
Kakeya inequality and raised the question of whether the power loss
could be removed~\cite[Remark~6.6]{BCT}. By further developing the heat
flow method, Tao~\cite[Theorem~1.3]{Tao} resolved this question away from
the endpoint in a more general setting. At the endpoint, however, his
argument yields an estimate with a logarithmic loss.
Tao~\cite[Remark~1.6]{Tao} conjectured that the endpoint estimate should
hold, possibly under additional regularity assumptions.

Our first result confirms Tao's conjecture under the original \(C^2\)
hypotheses. In fact, the argument extends to \(C^{1,1}\) submersions.

We write \(B=B^n(0,1)\) and \(2B=B^n(0,2)\). For a surjective linear
map \(L:\mathbb R^n\to\mathbb R^m\), we denote by
\(\sigma_{\min}(L)=\min_{|v|=1}|L^Tv|\) its smallest nonzero singular
value.

\begin{theorem}[Endpoint curved multilinear Kakeya inequality]\label{ck:curves}
Let \(n\geq2\) and \(A\geq1\). For each \(1\leq j\leq n\), let
\(\Omega_j\) be a finite nonempty set and let
\(\phi_{j,a}:2B\to\mathbb R^{n-1}\), \(a\in\Omega_j\), be \(C^2\)
submersions. Suppose that on \(2B\) each \(\phi=\phi_{j,a}\) satisfies
\begin{equation}\label{ck:bounds}
  \|D\phi\|\leq A,\qquad \|D^2\phi\|\leq A,\qquad
  \sigma_{\min}(D\phi)\geq A^{-1}.
\end{equation}
Let \(v_{j,a}(x)\) be a unit vector spanning \(\ker D\phi_{j,a}(x)\).
Suppose that for every \(x\in 2B\) and every choice of \(a_j\in\Omega_j\),
\begin{equation}\label{ck:wedge}
  |v_{1,a_1}(x)\wedge\cdots\wedge v_{n,a_n}(x)|\geq A^{-1}.
\end{equation}
Then for every \(\delta>0\),
\begin{equation}\label{ck:curvebound}
  \int_B\prod_{j=1}^n
  \left(\sum_{a\in\Omega_j}
  \mathbf 1_{\{|\phi_{j,a}(x)|\leq\delta\}}\right)^{1/(n-1)}\,dx
  \lesssim_{n,A}\delta^n\prod_{j=1}^n|\Omega_j|^{1/(n-1)}.
\end{equation}
\end{theorem}

The multilinear Kakeya inequality admits a natural generalisation in
which the underlying geometric data are governed by the Brascamp--Lieb
inequality~\cite{BL}. For surjective linear maps
\(B_j:\mathbb R^n\to\mathbb R^{n_j}\), \(1\leq n_j\leq n\), and
exponents \(p_j>0\), write \(\mathbf B=(B_j)_{j=1}^N\) and
\(\mathbf p=(p_j)_{j=1}^N\). Let \(\BL(\mathbf B,\mathbf p)\) be the
least constant for which
\begin{equation}\label{ck:bl}
  \int_{\mathbb R^n}\prod_{j=1}^N f_j(B_jx)^{p_j}\,dx
  \leq\BL(\mathbf B,\mathbf p)\prod_{j=1}^N\|f_j\|_1^{p_j}
\end{equation}
for all nonnegative \(f_j\in L^1(\mathbb R^{n_j})\).

A fundamental theorem of Lieb~\cite{Lieb} asserts that the
Brascamp--Lieb constant can be computed by testing on Gaussian functions.
A complete characterisation of its finiteness was subsequently obtained
by Bennett, Carbery, Christ and Tao~\cite[Theorem~1.15]{BBCT}.
More precisely, \(\BL(\mathbf B,\mathbf p)<\infty\) if and only if
\[
  \sum_{j=1}^N p_jn_j=n,\qquad
  \dim W\leq\sum_{j=1}^N p_j\dim B_jW
  \quad\text{for every subspace }W\subseteq\mathbb R^n.
\]

For a thorough account of Kakeya--Brascamp--Lieb inequalities and
their applications to Fourier restriction theory and decoupling, we
refer the reader to the survey of Zhang~\cite{ZhangSurvey}.
For neighbourhoods of affine subspaces, Bennett, Bez, Flock and
Lee~\cite[Theorem~1.2]{BBFL} proved a Kakeya--Brascamp--Lieb inequality
with a \(\delta^{-\varepsilon}\) loss. Zhang~\cite[Theorem~1.11]{Zhang}
removed this loss, and Zorin-Kranich~\cite[Theorem~1.3]{ZK} obtained a
refinement involving scale-dependent Brascamp--Lieb constants.
Both Zhang~\cite[Theorem~8.1]{Zhang} and
Zorin-Kranich~\cite[Theorem~1.7]{ZK} established inequalities for
algebraic varieties with explicit dependence on their degrees.
Building on this work, Duncan~\cite{Duncan} obtained a global nonlinear
Brascamp--Lieb inequality for a general class of algebraic maps.
In the present paper, we impose no algebraic assumptions on the fibres.

We now state our main theorem. For \(1\leq j\leq N\), let \(\Omega_j\)
be a finite nonempty set and let
\(\phi_{j,a}:2B\to\mathbb R^{n_j}\), \(a\in\Omega_j\), be \(C^2\)
submersions. For nonnegative \(g_{j,a}\in L^1(\mathbb R^{n_j})\), set
\[
  F_j(x)=\sum_{a\in\Omega_j}g_{j,a}(\phi_{j,a}(x)),\qquad
  M_j=\sum_{a\in\Omega_j}\|g_{j,a}\|_1.
\]
Write \(K_{j,a}(x)=\ker D\phi_{j,a}(x)\) for the tangent space to the
fibre of \(\phi_{j,a}\) through \(x\).

\begin{theorem}[Endpoint curved Kakeya--Brascamp--Lieb inequality]\label{ck:main}
Let \(A\geq1\), \(p_j>0\), \(1\leq n_j\leq n\), and suppose that
\(\sum_{j=1}^Np_jn_j=n\). Suppose that each \(\phi_{j,a}\) satisfies
\eqref{ck:bounds} on \(2B\) and that for every \(x\in 2B\) and every
choice of \(a_j\in\Omega_j\),
\begin{equation}\label{ck:trans}
  \BL\bigl((D\phi_{j,a_j}(x))_{j=1}^N,\mathbf p\bigr)\leq\Lambda<\infty.
\end{equation}
Then
\begin{equation}\label{ck:kbl}
  \int_B\prod_{j=1}^N F_j(x)^{p_j}\,dx
  \lesssim_{n,\mathbf p,A}\Lambda^2\prod_{j=1}^N M_j^{p_j}.
\end{equation}
\end{theorem}

The implicit constants in both theorems grow at most polynomially in
\(A\). When each family consists of a single map, the left-hand side of
\eqref{ck:kbl} is the nonlinear Brascamp--Lieb form. For fixed \(C^2\)
submersions, Bennett, Bez, Buschenhenke, Cowling and
Flock~\cite[Theorem~1.1]{BBBCF} obtained a local bound arbitrarily close
to the Brascamp--Lieb constant of the linearisation at the centre.
In \eqref{ck:kbl} the sum over each family is taken before raising the
corresponding factor to the power \(p_j\).

Theorem~\ref{ck:main} immediately implies Theorem~\ref{ck:curves}.

\medskip
\noindent\textit{Loomis--Whitney and Sobolev.}
The Loomis--Whitney inequality~\cite{LW} gives a short proof of the
endpoint Sobolev inequality. Here we
proceed in the opposite direction.
\[
  \begin{array}{@{}c@{\qquad}c@{\qquad}c@{}}
    \text{Loomis--Whitney} & \Longrightarrow & \text{Sobolev} \\[2pt]
    \big\downarrow && \big\downarrow \\[2pt]
    \text{Curved KBL} & \Longleftarrow & \text{Serre}
  \end{array}
\]
The vertical arrows denote generalisations. On the left,
Theorem~\ref{ck:main} replaces the coordinate lines in the
Loomis--Whitney inequality by families of curved fibres. On the right,
Serre's compensated integrability theorem~\cite{SerreDPT,Serre}
recovers the endpoint Sobolev inequality when applied to the matrix
field \(|u|I_n\). The lower arrow refers to our adaptation of Serre's
transport argument. For a curve with unit tangent \(v\), we integrate
\(\langle D^2\psi\,v,v\rangle\), where \(\psi\) is the transport potential.
For a fibre with tangent space \(K\), the corresponding quantity is
\(\det(D^2\psi|_K)\).

\medskip
\noindent\textit{The proof.}
Optimal transport has a long history in the study of Brascamp--Lieb
inequalities. In particular, Barthe~\cite{Barthe} gave an optimal
transport proof of the Brascamp--Lieb inequality. His argument seems
difficult to generalise to the Kakeya--Brascamp--Lieb setting.

Our approach is motivated by Serre's work on compensated
integrability~\cite{SerreDPT,Serre}. Following Serre's argument, we use
Brenier's theorem~\cite{Brenier} to construct a convex function with
prescribed Hessian determinant. This idea works particularly well with
the duality argument in Section~\ref{ckbl:dual}.

A Gaussian test in the Brascamp--Lieb inequality allows us to dominate
a power of the Hessian determinant by a product of determinants
restricted to the tangent spaces of the fibres. This gives a pointwise
factorisation of the dual function in the spirit of Carbery, H\"anninen
and Valdimarsson~\cite{CHV}.

The main ingredient of our proof is an estimate for the integral of a
restricted Hessian determinant along a curved fibre. The difficulty
here is that the restriction of a convex function to a curved fibre
need no longer be convex. We overcome this difficulty by introducing
a suitable quadratic correction in fibre coordinates.

\medskip
\noindent\textit{The counterexample.}
For families of Lipschitz graphs, Guth~\cite[Theorem~7]{GuthShort}
established a multilinear Kakeya inequality with a loss of
\(\delta^{-\varepsilon}\), provided that the Lipschitz constants are
sufficiently small depending on \(\varepsilon\).
Weigt~\cite[p.~19]{Weigt} reports an announcement by Cs\"ornyei and
Jones that the Lipschitz multilinear Kakeya inequality fails in a
neighbourhood of the critical exponent.

Our second main result, Proposition~\ref{ckbl:counterexample}, shows
that quantitative first derivative bounds alone are insufficient for
the endpoint estimate in dimensions \(n\geq3\). This failure persists
even for smooth curves of unit length whose tangent vectors are confined
to arbitrarily narrow fixed cones about the coordinate axes.

\medskip
\medskip
\noindent\textit{Independent work.}
After the first version of this paper appeared, Brazitikos and
Carbery~\cite{BC} posted an independent preprint in which they developed
a closely related approach to Kakeya--Brascamp--Lieb inequalities via
optimal transport and factorisation. In particular, they also resolved
Tao's endpoint conjecture and established a weighted multilinear Kakeya
inequality for curves~\cite[Theorem~4.3]{BC}. Their two-dimensional
example~\cite[Remark~4.5]{BC} shows that the exponent two on the wedge
product in their weighted inequality is optimal in general.

An earlier draft of ours also contained a sharpness example for the
exponent two in the corresponding Brascamp--Lieb weight. We note,
however, that for general unnormalised Brascamp--Lieb data, neither
linear nor quadratic dependence on the Brascamp--Lieb constant is
uniformly preferable, since the constant may be either greater or
less than one.

They also established a Kakeya--Brascamp--Lieb inequality for curved
cylinders~\cite[Theorem~4.4]{BC}, closely related to
Theorem~\ref{ck:main}. A key ingredient in both proofs is an integral
estimate for restricted Hessian determinants along curved fibres
(see~\cite[(24)]{BC}).

\medskip
\noindent\textit{Other applications of the Monge--Amp\`ere equation.}
Lewko~\cite[Theorem~1]{Lewko} proved the global endpoint multilinear
restriction estimate for the paraboloid. Following an idea of
OpenAI~\cite[Section~4]{OAI}, he solves a Monge--Amp\`ere equation on
each time slice with the total mass density of the Schr\"odinger
solutions as the right-hand side.

In characteristic zero, Xiyu Hu~\cite[Theorem~1.1]{Hu} recovered Chao and
Yu's sharp bound for joints, including the equality case, by
combining projections of a complex Monge--Amp\`ere measure with harmonic
comparison along lines.

\medskip
\noindent\textit{A personal remark.}
The authors believe that the Monge--Amp\`ere equation will play a central
role in harmonic analysis, much as the polynomial method has.
We sincerely hope to witness this chapter of mathematical history as it
unfolds. The parallel extends to the techniques themselves. Indeed, we are tempted
to regard the Monge--Amp\`ere equation as the polynomial method expressed
in the coordinates best suited to harmonic analysis. This correspondence
lends considerable support to Andr\'e Weil's view of mathematical analogy,
captured in the image of the Rosetta Stone~\cite[p.~340]{Weil}.

\section{Proof of the endpoint curved Kakeya--Brascamp--Lieb inequality}
\label{ckbl:section}

Our proof is based on the observation that the Brascamp--Lieb inequality
controls a suitable product of restricted Hessian determinants from below,
while the convexity and Lipschitz continuity of the potential allow us to
control their integrals along fibres from above. The Monge--Amp\`ere
equation provides the link between these two estimates.

A key feature of our argument is the complete separation of transversality
and curvature. 
\begin{itemize}
	\item Transversality enters only through the determinant inequality
	\item Curvature enters only through the fibre estimate.
\end{itemize}

Throughout this section, we write
\[
  k_j=n-n_j,\qquad P=\sum_{j=1}^N p_j.
\]
Recall that the scaling condition
\[
  \sum_{j=1}^N p_jn_j=n
\]
gives
\[
  \sum_{j=1}^N p_jk_j=n(P-1).
\]
In particular, \(P\geq1\).

\subsection{A determinant inequality}\label{ckbl:sec-det}

Let \(H\) be a positive semidefinite \(n\times n\) matrix and let
\(K\subseteq\mathbb R^n\) be a \(k\)-dimensional subspace.
Choose an orthonormal basis \(u_1,\ldots,u_k\) of \(K\) and set
\(U=(u_1,\ldots,u_k)\). The restriction of the quadratic form
\(\langle Hx,x\rangle\) to \(K\) is represented by the \(k\times k\) matrix
\[
  H|_K\coloneqq
  \begin{pmatrix}
    \langle Hu_1,u_1\rangle & \cdots & \langle Hu_k,u_1\rangle\\
    \vdots & \ddots & \vdots\\
    \langle Hu_1,u_k\rangle & \cdots & \langle Hu_k,u_k\rangle
  \end{pmatrix}
  =U^THU.
\]
In particular, we define
\[
  \det(H|_K)=\det(U^THU).
\]
This quantity is independent of the choice of orthonormal basis. 

We adopt the convention that \(\det(H|_{\{0\}})=1\).

\begin{lemma}[Determinant inequality]\label{ckbl:det}
Let \(B_j:\mathbb R^n\to\mathbb R^{n_j}\) be surjective linear maps and
let \(K_j=\ker B_j\). Suppose that
\(\BL(\mathbf B,\mathbf p)<\infty\).
Then for every positive definite matrix \(H\),
\begin{equation}\label{ckbl:deteq}
  (\det H)^{P-1}
  \leq\BL(\mathbf B,\mathbf p)^2
  \prod_{j=1}^N
  \left[\det(B_jB_j^T)\det(H|_{K_j})\right]^{p_j}.
\end{equation}
If \(P>1\), the inequality extends to positive semidefinite matrices.
\end{lemma}

\begin{proof}
Let \(S\) be a positive definite \(n\times n\) matrix and set
\[
  S_j=B_jSB_j^T,\qquad L=\sum_{j=1}^N p_jB_j^TS_j^{-1}B_j.
\]
Since \(B_j\) is surjective, \(S_j\) is positive definite. 

The idea is to test the Brascamp--Lieb inequality \eqref{ck:bl} with Gaussian functions
\[
  f_j(y)=\exp(-\pi y^TS_j^{-1}y).
\]
Since
\[
  \|f_j\|_1=(\det S_j)^{1/2},
\]
we obtain
\begin{equation*}
  \begin{aligned}
    (\det L)^{-1/2}
    &=\int_{\mathbb R^n}\exp(-\pi x^TLx)\,dx\\
    &=\int_{\mathbb R^n}\prod_{j=1}^N f_j(B_jx)^{p_j}\,dx\\
    &\leq\BL(\mathbf B,\mathbf p)
    \prod_{j=1}^N(\det S_j)^{p_j/2}.
  \end{aligned}
  \tag{A}\label{ckbl:gaussian}
\end{equation*}
On the other hand, by the cyclicity of the trace and the scaling condition,
\[
\begin{aligned}
	\operatorname{tr}(SL)
	&=\sum_{j=1}^N p_j\operatorname{tr}(SB_j^T S_j^{-1}B_j)\\
	&=\sum_{j=1}^N p_j\operatorname{tr}(S_j^{-1}B_jSB_j^T)\\
	&=\sum_{j=1}^N p_jn_j=n.
\end{aligned}
\]
Since \(S\) and \(L\) are positive definite, all eigenvalues of \(SL\)
are positive. Applying the arithmetic--geometric mean inequality to these
eigenvalues, we obtain
\begin{equation*}
	\det S\cdot\det L
	=\det(SL)
	\leq\left(\frac{\operatorname{tr}(SL)}{n}\right)^n
	=1.
	\tag{B}\label{ckbl:amgm}
\end{equation*}
Combining \eqref{ckbl:gaussian} and \eqref{ckbl:amgm}, we obtain
\[
  \begin{aligned}
    \det S
    &\leq(\det L)^{-1}\\
    &\leq\BL(\mathbf B,\mathbf p)^2
    \prod_{j=1}^N\det(B_jSB_j^T)^{p_j}.
  \end{aligned}
\]

See also \cite[Theorem~3, (5)]{DT} for the corresponding formulation
of the Brascamp--Lieb constant in terms of covariance matrices.

Taking \(S=H^{-1}\), it remains to establish the identity
\[
  \det(B_jH^{-1}B_j^T)
  =\frac{\det(B_jB_j^T)\det(H|_{K_j})}{\det H}.
\]

Choose an orthonormal basis \(u_1,\ldots,u_{k_j}\) of \(K_j\) and set
\(U_j=(u_1,\ldots,u_{k_j})\). Since \(u_i\in\ker B_j\) for every \(i\),
\[
  B_jU_j=(B_ju_1,\ldots,B_ju_{k_j})=0.
\]
Set
\[
  Q_j=(U_j,\ B_j^T),\qquad X_j=(U_j,\ H^{-1}B_j^T).
\]
A direct computation gives
\[
  \begin{aligned}
    Q_j^TX_j
    &=
    \begin{pmatrix} U_j^T\\ B_j \end{pmatrix}
    \begin{pmatrix} U_j&H^{-1}B_j^T \end{pmatrix}\\
    &=
    \begin{pmatrix}
      I_{k_j}&U_j^TH^{-1}B_j^T\\
      0&B_jH^{-1}B_j^T
    \end{pmatrix}
  \end{aligned}
\]
and
\[
  \begin{aligned}
    Q_j^THX_j
    &=
    \begin{pmatrix} U_j^T\\ B_j \end{pmatrix}
    \begin{pmatrix} HU_j&B_j^T \end{pmatrix}\\
    &=
    \begin{pmatrix}
      U_j^THU_j&0\\
      B_jHU_j&B_jB_j^T
    \end{pmatrix}.
  \end{aligned}
\]
Consequently,
\[
  \begin{aligned}
    \det(H|_{K_j})\det(B_jB_j^T)
    &=\det(U_j^THU_j)\det(B_jB_j^T)\\
    &=\det(Q_j^THX_j)\\
    &=\det H\cdot\det(Q_j^TX_j)\\
    &=\det H\cdot\det(B_jH^{-1}B_j^T).
  \end{aligned}
\]
This proves the desired identity.

It follows that
\[
  \begin{aligned}
    \frac1{\det H}
    &\leq\BL(\mathbf B,\mathbf p)^2
    \prod_{j=1}^N\det(B_jH^{-1}B_j^T)^{p_j}\\
    &=\BL(\mathbf B,\mathbf p)^2
    \prod_{j=1}^N
    \left[
    \frac{\det(B_jB_j^T)\det(H|_{K_j})}{\det H}
    \right]^{p_j}\\
    &=\frac{\BL(\mathbf B,\mathbf p)^2}
    {(\det H)^P}
    \prod_{j=1}^N
    \left[\det(B_jB_j^T)\det(H|_{K_j})\right]^{p_j}.
  \end{aligned}
\]
Multiplying both sides by \((\det H)^P\) gives \eqref{ckbl:deteq}.

For \(P>1\), the positive semidefinite case follows by applying the above
inequality to \(H+\varepsilon I_n\) and letting \(\varepsilon\downarrow0\).
\end{proof}

\begin{remark}
In the multilinear Kakeya setting, \(N=n\), \(K_j=\mathbb R v_j\) and
\(p_j=\frac1{n-1}\), where \(v_j\in\mathbb S^{n-1}\).
Assuming that \(B_jB_j^T=I_{n-1}\), we have
\[
  \det(H|_{K_j})=\langle Hv_j,v_j\rangle
\]
and
\[
  \BL(\mathbf B,\mathbf p)
  =|\det(v_1,\ldots,v_n)|^{-\frac1{n-1}}.
\]
Thus the determinant inequality reduces to
\[
  |\det(v_1,\ldots,v_n)|^2\det H
  \leq\prod_{j=1}^n\langle Hv_j,v_j\rangle.
\]
This is precisely Hadamard's inequality applied to the vectors
\(H^{1/2}v_1,\ldots,\allowbreak H^{1/2}v_n\).
\end{remark}

\subsection{Reduction to a fibre estimate}\label{ckbl:dual}
The following lemma is a standard consequence of Brenier's theorem
\cite[Theorem~3.1]{DF} and McCann's change of variables formula
\cite[Corollary~4.3, Theorem~4.4 and Remark~4.5]{McCann1997},
applied to the transport from \(f(x)\,dx\) to the uniform probability
measure on the unit ball. A similar use of the Monge--Amp\`ere equation appears in
Serre's proof of compensated integrability~\cite[Section~4.1]{SerreDPT}.

\begin{lemma}[Monge--Amp\`ere equation]\label{ckbl:ma}
	Let \(f\) be a compactly supported probability density on \(\mathbb R^n\).
	Then there exists a convex \(1\)-Lipschitz function
	\(\psi:\mathbb R^n\to\mathbb R\) satisfying
	\begin{equation}\label{ckbl:maeq}
		\det D^2\psi(x)=\omega_n f(x)
		\qquad\text{for a.e. }x\in\mathbb R^n,
	\end{equation}
	where \(\omega_n=|B^n(0,1)|\) and \(D^2\psi\) denotes the Alexandrov
	Hessian of \(\psi\).
\end{lemma}

The following fibre estimate is the main geometric ingredient in our proof.

\begin{lemma}[Fibre estimate]\label{ckbl:fibre}
Let
\[
  \phi:B^n(0,2)\to\mathbb R^{n-k},
  \qquad 0\leq k<n,
\]
be a \(C^2\) submersion satisfying
\[
  \|D\phi\|\leq A,\qquad
  \|D^2\phi\|\leq A,\qquad
  \sigma_{\min}(D\phi)\geq A^{-1}.
\]
Write \(K(x)=\ker D\phi(x)\).

Suppose that \(\psi:\mathbb R^n\to\mathbb R\) is convex and
\(1\)-Lipschitz. Then for every nonnegative \(g\in L^1(\mathbb R^{n-k})\),
\begin{equation}\label{ckbl:fibreeq}
  \int_{B^n(0,1)}g(\phi(x))
  \det\bigl(D^2\psi(x)|_{K(x)}\bigr)\,dx
  \lesssim_{n,A}\|g\|_1.
\end{equation}
\end{lemma}

We postpone the proof of Lemma~\ref{ckbl:fibre} to the next subsection
and first show how Theorem~\ref{ck:main} follows from the preceding three lemmas.

\begin{proof}[Proof of Theorem~\ref{ck:main}]
Recall that
\[
  F_j(x)=\sum_{a\in\Omega_j}g_{j,a}(\phi_{j,a}(x)),
  \qquad
  M_j=\sum_{a\in\Omega_j}\|g_{j,a}\|_1,
\]
and
\[
  K_{j,a}(x)=\ker D\phi_{j,a}(x).
\]
For simplicity, write \(B=B^n(0,1)\).

Fix \(x\in B\) and \(a_j\in\Omega_j\), \(1\leq j\leq N\). Write
$
  B_j=D\phi_{j,a_j}(x).
$
By \eqref{ck:bounds}, for every \(v\in\mathbb R^{n_j}\),
\[
  \begin{aligned}
    v^TB_jB_j^Tv
    &=|B_j^Tv|^2\\
    &\leq\|B_j^T\|^2|v|^2\\
    &=\|B_j\|^2|v|^2\\
    &\leq A^2|v|^2.
  \end{aligned}
\]
Thus \(B_jB_j^T\preceq A^2I_{n_j}\). Hence
\[
  \det(B_jB_j^T)
  =\prod_{i=1}^{n_j}\lambda_i(B_jB_j^T)
  \leq A^{2n_j}.
\]
Applying Lemma~\ref{ckbl:det} and \eqref{ck:trans}, we obtain
\[
  \begin{aligned}
    (\det H)^{P-1}
    &\leq\BL(\mathbf B,\mathbf p)^2
    \prod_{j=1}^N
    \left[
    \det(B_jB_j^T)
    \det\bigl(H|_{K_{j,a_j}(x)}\bigr)
    \right]^{p_j}\\
    &\leq\Lambda^2\prod_{j=1}^N
    \left[
    A^{2n_j}\det\bigl(H|_{K_{j,a_j}(x)}\bigr)
    \right]^{p_j}\\
    &=A^{2n}\Lambda^2\prod_{j=1}^N
    \det\bigl(H|_{K_{j,a_j}(x)}\bigr)^{p_j},
  \end{aligned}
\]
where the last equality follows from the scaling condition
\(\sum_{j=1}^Np_jn_j=n\).

The case \(P=1\) is trivial by Lemma~\ref{ckbl:fibre} and H\"older's
inequality, since \(k_j=0\) for every \(j\) and the preceding estimate
with \(H=I_n\) gives \(1\leq A^{2n}\Lambda^2\).

Assume that \(P>1\). By duality, it suffices to show that
\[
  \int_B h(x)\prod_{j=1}^N F_j(x)^{p_j/P}\,dx
  \lesssim_{n,\mathbf p,A}
  \Lambda^{2/P}\prod_{j=1}^N M_j^{p_j/P}
\]
for every nonnegative \(h\in C_c^\infty(B)\) satisfying
\[
  \|h\|_{L^{P'}}=1,\qquad P'=\frac{P}{P-1}.
\]

Extend \(h\) by zero outside \(B\). Since \(h^{P'}\) is a probability
density, by Lemma~\ref{ckbl:ma} there exists a convex \(1\)-Lipschitz
function \(\psi:\mathbb R^n\to\mathbb R\) satisfying
\[
  \det D^2\psi(x)=\omega_n h(x)^{P'}
  \qquad\text{for a.e. }x\in\mathbb R^n.
\]
Applying the determinant inequality with \(H=D^2\psi(x)\), we obtain
\[
  \begin{aligned}
    \omega_n^{P-1}h(x)^P
    &=\bigl(\omega_n h(x)^{P'}\bigr)^{P-1}\\
    &=\bigl(\det D^2\psi(x)\bigr)^{P-1}\\
    &\leq A^{2n}\Lambda^2
    \prod_{j=1}^N
    \det\bigl(D^2\psi(x)|_{K_{j,a_j}(x)}\bigr)^{p_j}
  \end{aligned}
\]
for every choice of \(a_j\in\Omega_j\).

For each \(1\leq j\leq N\), define
\[
  D_j(x)=\min_{a\in\Omega_j}
  \det\bigl(D^2\psi(x)|_{K_{j,a}(x)}\bigr).
\]
Since the preceding inequality holds for every choice of
\(a_j\in\Omega_j\), we may take the minimum in each family independently
to obtain
\begin{equation}\label{ckbl:pointwise}
  \omega_n^{P-1}h(x)^P
  \leq A^{2n}\Lambda^2
  \prod_{j=1}^N D_j(x)^{p_j}.
\end{equation}
On the other hand, by Lemma~\ref{ckbl:fibre},
\begin{equation}\label{ckbl:integral}
  \begin{aligned}
    \int_B F_j(x)D_j(x)\,dx
    &=\sum_{a\in\Omega_j}\int_B
    g_{j,a}(\phi_{j,a}(x))D_j(x)\,dx\\
    &\leq\sum_{a\in\Omega_j}\int_B
    g_{j,a}(\phi_{j,a}(x))
    \det\bigl(D^2\psi(x)|_{K_{j,a}(x)}\bigr)\,dx\\
    &\lesssim_{n,A}\sum_{a\in\Omega_j}\|g_{j,a}\|_1\\
    &=M_j.
  \end{aligned}
\end{equation}

Combining \eqref{ckbl:pointwise} and \eqref{ckbl:integral} with
H\"older's inequality, and using \(\sum_{j=1}^N\frac{p_j}{P}=1\),
we conclude that
\[
  \begin{aligned}
    \int_B h\prod_{j=1}^N F_j^{p_j/P}\,dx
    &\lesssim_{n,\mathbf p,A}
    \Lambda^{2/P}
    \int_B\prod_{j=1}^N(F_jD_j)^{p_j/P}\,dx\\
    &\lesssim_{n,\mathbf p,A}
    \Lambda^{2/P}
    \prod_{j=1}^N
    \left[\int_B F_jD_j\,dx\right]^{p_j/P}\\
    &\lesssim_{n,\mathbf p,A}
    \Lambda^{2/P}\prod_{j=1}^N M_j^{p_j/P}.
  \end{aligned}
\]
This proves the desired result.
\end{proof}

\subsection{Proof of the fibre estimate}\label{ckbl:fibreproof}

We shall use the following quantitative version of the inverse function
theorem (see \cite[proof of Theorem~9.24]{Rudin}). The estimate on
\(D^2G\) follows by differentiating \(F\circ G=\mathrm{id}\) twice.

\begin{inversefunction}
	Let \(A\geq1\), \(r=\frac1{2A^2}\), and let
	\(F:B^n(x_0,r)\to\mathbb R^n\) be a \(C^2\) map satisfying
	\[
	F(x_0)=0,\qquad
	\|(DF(x_0))^{-1}\|\leq A,\qquad
	\|D^2F\|_\infty\leq A.
	\]
	Then \(F\) is a \(C^2\)-diffeomorphism onto its image, and
	\[
	B^n\left(0,\frac r{2A}\right)
	\subseteq F(B^n(x_0,r)).
	\]
	Moreover, its inverse \(G=F^{-1}\) satisfies
	\[
	\|DG\|\leq2A,\qquad \|D^2G\|\leq8A^4.
	\]
\end{inversefunction}

We are now ready to prove the fibre estimate.

\begin{proof}[Proof of Lemma~\ref{ckbl:fibre}]
By an approximation argument, we may assume that \(\psi\) is smooth and \(D^2\psi\) is positive definite. 

\medskip
\noindent\textbf{Step 1. Construction of local coordinates.}\par\nobreak

Fix \(x_0\in B^n(0,1)\). Choose an orthonormal basis \(u_1,\ldots,u_k\) of \(K(x_0)\) and set \(U=(u_1,\ldots,u_k)\). Define
\[
  \begin{aligned}
    \Theta:B^n(0,2)&\longrightarrow
    \mathbb R^k\times\mathbb R^{n-k},\\
    x&\longmapsto
    \begin{pmatrix}
      U^T(x-x_0)\\
      \phi(x)-\phi(x_0)
    \end{pmatrix}.
  \end{aligned}
\]
Clearly, \(\Theta(x_0)=0\). Writing \(B_0=D\phi(x_0)\), we have
\[
  \begin{aligned}
    D\Theta(x_0)D\Theta(x_0)^T
    &=\begin{pmatrix}U^T\\ B_0\end{pmatrix}
    \begin{pmatrix}U&B_0^T\end{pmatrix}\\
    &=\begin{pmatrix}
      U^TU&U^TB_0^T\\
      B_0U&B_0B_0^T
    \end{pmatrix}\\
    &=\begin{pmatrix}
      I_k&0\\
      0&B_0B_0^T
    \end{pmatrix}\\
    &\succeq A^{-2}I_n,
  \end{aligned}
\]
where we have used the fact that \(B_0U=0\). Consequently,
\[
  \|(D\Theta(x_0))^{-1}\|\leq A,\qquad
  \|D^2\Theta\|_\infty\leq A.
\]

Set
\[
  r=\frac1{2A^2},\qquad
  W=\Theta(B^n(x_0,r)).
\]
Since \(A\geq1\), we have \(B^n(x_0,r)\subseteq B^n(0,2)\). By the quantitative inverse function theorem,
\[
  \Theta|_{B^n(x_0,r)}:B^n(x_0,r)\longrightarrow W
\]
is a \(C^2\)-diffeomorphism and
\[
  B^n\left(0,\frac r{2A}\right)\subseteq W.
\]
Taking
\[
  \rho=\frac r{4A},\qquad
  Q=B^k(0,\rho)\times B^{n-k}(0,\rho),
\]
we have
\[
  Q\subseteq B^n\left(0,\frac r{2A}\right)\subseteq W.
\]
Define
$
  V=\bigl(\Theta|_{B^n(x_0,r)}\bigr)^{-1}(Q).
$
Then \(\Theta|_V\) admits a \(C^2\) inverse
\[
  \begin{aligned}
    X:B^k(0,\rho)\times B^{n-k}(0,\rho)
    &\longrightarrow V,\\
    (\xi,y)&\longmapsto X(\xi,y),
  \end{aligned}
\]
satisfying
\[
  \|DX\|\leq2A,\qquad \|D^2X\|\leq8A^4.
\]
In particular,
\begin{equation}\label{ckbl:coords}
  U^T(X(\xi,y)-x_0)=\xi,\qquad
  \phi(X(\xi,y))=y+\phi(x_0).
\end{equation}

We claim that \(V\) contains a ball centred at \(x_0\) whose radius depends only on \(A\). Indeed, since
\[
  \|D\Theta(x)\|
  \leq\sqrt{1+\|D\phi(x)\|^2}
  \leq2A,
\]
taking \(s=\rho/(2A)\), we obtain
\[
  |\Theta(x)|
  =|\Theta(x)-\Theta(x_0)|
  \leq2A|x-x_0|<\rho
\]
for every \(x\in B^n(x_0,s)\). Thus
\[
  B^n(x_0,s)\subseteq V\subseteq B^n(0,2).
\]
Since \(B^n(0,1)\) can be covered by \(O_{n,A}(1)\) such coordinate neighbourhoods, it suffices to prove the estimate
\[
  \int_V g(\phi(x))
  \det\bigl(D^2\psi(x)|_{K(x)}\bigr)\,dx
  \lesssim_{n,A}\|g\|_1.
\]

\medskip
\noindent\textbf{Step 2. Recovering convexity by a quadratic correction.}\par\nobreak

Suppose first that \(k\geq1\). For fixed \(y\in B^{n-k}(0,\rho)\), define
\[
  \psi_y(\xi)=\psi(X(\xi,y)),
  \qquad \xi\in B^k(0,\rho).
\]
Write
\[
  x=X(\xi,y),\qquad T=D_\xi X(\xi,y).
\]
By the chain rule, we have
\[
  \begin{aligned}
    \nabla\psi_y(\xi)
    &=T^T\nabla\psi(x),\\
    D^2\psi_y(\xi)
    &=T^TD^2\psi(x)T
      +\sum_{\ell=1}^n
      (\partial_\ell\psi)(x)D_\xi^2X_\ell(\xi,y)\\
    &\eqqcolon T^TD^2\psi(x)T+E.
  \end{aligned}
\]
There are two difficulties in the curved case.
\begin{itemize}
  \item[\(\bullet\)] The columns of \(T\) need not form an orthonormal basis of \(K(x)\).
  \item[\(\bullet\)] The function \(\psi_y\) is not necessarily convex because of the additional term \(E\).
\end{itemize}
We now deal with these two difficulties.

\medskip
\noindent\textbf{The restricted determinant.}
Recall that the columns of \(U\) form an orthonormal basis of \(K(x_0)\).
We first show that the columns of \(T\) form a basis of \(K(x)\).

Differentiating the two identities in \eqref{ckbl:coords} with respect
to \(\xi\), we obtain
\[
  U^TT=I_k,\qquad D\phi(x)T=0.
\]
The first identity implies that
\[
  T^TT\succeq I_k,\qquad \operatorname{rank}T=k.
\]
On the other hand, the second identity, together with \(\dim K(x)=k=\operatorname{rank}T\) implies that
$
  \operatorname{Im}T=K(x).
$
Thus the columns of \(T\) form a basis of \(K(x)\).

We are now ready to relate \(\det(T^TD^2\psi(x)T)\) and
\(\det(D^2\psi(x)|_{K(x)})\), where the latter is defined with respect to
an orthonormal basis of \(K(x)\).

Choose an orthonormal basis \(w_1,\ldots,w_k\) of \(K(x)\) and set
\(W=(w_1,\ldots,w_k)\). By definition,
\[
  \det\bigl(D^2\psi(x)|_{K(x)}\bigr)
  =\det(W^TD^2\psi(x)W).
\]
Since the columns of \(T\) and \(W\) form two bases of the same subspace,
there exists \(R\in\operatorname{GL}(k,\mathbb R)\) such that
$
  T=WR.
$
Consequently,
\[
  \begin{aligned}
    \det(T^TD^2\psi(x)T)
    &=\det(R^TW^TD^2\psi(x)WR)\\
    &=(\det R)^2\det(W^TD^2\psi(x)W)\\
    &=(\det R)^2\det\bigl(D^2\psi(x)|_{K(x)}\bigr).
  \end{aligned}
\]
Moreover, since \(W^TW=I_k\),
\[
  T^TT=R^TW^TWR=R^TR,
\]
so
\[
  (\det R)^2=\det(T^TT)\geq1.
\]
It follows that
\begin{equation}\label{ckbl:comparison}
  \det\bigl(D^2\psi(x)|_{K(x)}\bigr)
  \leq\det(T^TD^2\psi(x)T).
\end{equation}

\medskip
\noindent\textbf{Recovering convexity.}
The key observation is that the error term \(E\) involves only first
derivatives of \(\psi\). Indeed, for every unit vector \(v\in\mathbb R^k\),
\[
  \begin{aligned}
    |v^TEv|
    &=\left|\sum_{\ell=1}^n
      (\partial_\ell\psi)(x)
      D_\xi^2X_\ell(\xi,y)[v,v]\right|\\
    &=\left|
      \left\langle\nabla\psi(x),
      D_\xi^2X(\xi,y)[v,v]\right\rangle
      \right|\\
    &\leq|\nabla\psi(x)|\,\|D_\xi^2X(\xi,y)\|\\
    &\leq8A^4,
  \end{aligned}
\]
where the last inequality follows from the \(1\)-Lipschitz continuity of
\(\psi\) and the bound on \(D^2X\). Thus
\[
  \|E\|\leq8A^4.
\]

We can therefore recover convexity by adding a quadratic function. Define
\[
  \Psi_y(\xi)=\psi_y(\xi)+\frac C2|\xi|^2,
  \qquad C=8A^4.
\]
Then
\[
  \nabla\Psi_y(\xi)=T^T\nabla\psi(x)+C\xi
\]
and
\[
  \begin{aligned}
    D^2\Psi_y(\xi)
    &=D^2\psi_y(\xi)+CI_k\\
    &=T^TD^2\psi(x)T+E+CI_k\\
    &\succeq T^TD^2\psi(x)T\\
    &\succ0.
  \end{aligned}
\]
Thus \(\Psi_y\) is strictly convex. Moreover, by \eqref{ckbl:comparison}
and the monotonicity of the determinant on positive semidefinite matrices,
\begin{equation}\label{ckbl:dominate}
  \det\bigl(D^2\psi(x)|_{K(x)}\bigr)
  \leq\det(T^TD^2\psi(x)T)
  \leq\det D^2\Psi_y(\xi).
\end{equation}

\medskip
\noindent\textbf{Step 3. Integrating along the fibres.}\par\nobreak

Since \(\Psi_y\) is strictly convex, its gradient is injective. Furthermore,
\[
  \begin{aligned}
    |\nabla\Psi_y(\xi)|
    &=|T^T\nabla\psi(x)+C\xi|\\
    &\leq\|T\|\,|\nabla\psi(x)|+C|\xi|\\
    &\leq2A+C\rho\\
    &\lesssim_{n,A}1.
  \end{aligned}
\]
Hence, by the change of variables formula,
\begin{equation}\label{ckbl:area}
  \begin{aligned}
    \int_{B^k(0,\rho)}\det D^2\Psi_y(\xi)\,d\xi
    &=\bigl|\nabla\Psi_y(B^k(0,\rho))\bigr|\\
    &\leq\bigl|B^k(0,2A+C\rho)\bigr|\\
    &=\omega_k(2A+C\rho)^k\\
    &\lesssim_{n,A}1.
  \end{aligned}
\end{equation}

Since
\[
  |\det DX(\xi,y)|
  \leq\|DX(\xi,y)\|^n
  \leq(2A)^n,
\]
the change of variables \(x=X(\xi,y)\), Fubini's theorem and
\eqref{ckbl:dominate}--\eqref{ckbl:area} give
\[
  \begin{aligned}
    &\int_V g(\phi(x))
      \det\bigl(D^2\psi(x)|_{K(x)}\bigr)\,dx\\
    &\quad=\int_{|y|<\rho}g(y+\phi(x_0))\times
      \left[
      \int_{|\xi|<\rho}
      \det\bigl(D^2\psi(X(\xi,y))|_{K(X(\xi,y))}\bigr)
      |\det DX(\xi,y)|\,d\xi
      \right]dy\\
    &\quad\leq(2A)^n
      \int_{|y|<\rho}g(y+\phi(x_0))
      \left[
      \int_{|\xi|<\rho}\det D^2\Psi_y(\xi)\,d\xi
      \right]dy\\
    &\quad\lesssim_{n,A}
      \int_{|y|<\rho}g(y+\phi(x_0))\,dy\\
    &\quad\lesssim_{n,A}\|g\|_1.
  \end{aligned}
\]
When \(k=0\), the restricted determinant is identically one, and the same
estimate follows directly from the change of variables \(x=X(y)\).

Summing over the coordinate neighbourhoods completes the proof of
Lemma~\ref{ckbl:fibre}.
\end{proof}

\begin{remark}
The conclusion of Theorem~\ref{ck:main} remains valid for \(C^{1,1}\) submersions,
with the assumption \(\|D^2\phi\|\leq A\) replaced by
$ \operatorname{Lip}(D\phi)\leq A.$
\end{remark}
\section{A counterexample under first derivative bounds}
\label{ckbl:countersection}

The second derivative bounds enter only through the fibre estimate.
We show that they cannot be dropped, even for smooth curves with
tangents in arbitrarily narrow cones about the coordinate axes.

Let \(n\geq3\) and \(p=1/(n-1)\). Write \(N_\delta(\gamma)\) for the
closed \(\delta\)-neighbourhood of a curve \(\gamma\).

\begin{proposition}\label{ckbl:counterexample}
	For every \(\eta>0\), there exist a sequence \(\delta\downarrow0\) and,
	for each such \(\delta\), finite families \(\Gamma_1,\ldots,\Gamma_n\) of smooth
	curves of length one in \(\mathbb R^n\) such that
	\(\angle(\gamma'(t),e_j)<\eta\) for every \(\gamma\in\Gamma_j\) and
	\begin{equation}\label{ckbl:ratio}
		\frac{\displaystyle\int_{B^n(0,1)}
			\prod_{j=1}^n\left(\sum_{\gamma\in\Gamma_j}
			\mathbf 1_{N_\delta(\gamma)}(x)\right)^p\,dx}
		{\displaystyle\delta^n\prod_{j=1}^n|\Gamma_j|^p}
		\longrightarrow\infty.
	\end{equation}
\end{proposition}

It suffices to consider \(\eta>0\) sufficiently small depending on \(n\).
Set
\[
\ell=\frac1{4\sqrt n},\qquad Q=(0,\ell)^n,\qquad
C_j=\{v\in\mathbb R^n:v\cdot e_j>|v|\cos\eta\}.
\]

\subsection{Reduction to divergence-free fields}
\label{ckbl:reduction}

\begin{lemma}\label{ckbl:flow}
	It suffices to construct smooth matrix fields \(W=(V_1,\ldots,V_n)\)
	on \(\mathbb R^n\) satisfying
	\begin{equation}\label{ckbl:fields}
		W=I_n\ \text{outside }Q,\qquad
		\operatorname{div}V_j=0,\qquad V_j(x)\in C_j,
	\end{equation}
	for which, writing \(\rho_j=V_j\cdot e_j\), the integral
	\begin{equation}\label{ckbl:mass}
		\int_Q(\rho_1\cdots\rho_n)^p\,dx
	\end{equation}
	is arbitrarily large.
\end{lemma}

\begin{proof}
	Fix \(j\) and identify \(e_j^\perp\) with \(\mathbb R^{n-1}\).
	For \(x=te_j+y\), \(y\in e_j^\perp\), write
	\(V_j=\rho_j(e_j+u_j)\), where \(u_j\perp e_j\) and
	\(|u_j|<\tan\eta\). Let \(Y_b\) solve
	\[
	Y_b'(t)=u_j(te_j+Y_b(t)),\qquad Y_b(0)=b.
	\]
	
	We have \(\partial_t\rho_j+\operatorname{div}_y(\rho_j u_j)=0\)
	and \(\rho_j|_{e_j^\perp}=1\). Since \(u_j\) vanishes near the boundary
	of \(E=[-1,1]^{n-1}\), the flow representation of the continuity
	equation~\cite[Proposition~2.1]{AC} gives
	\begin{equation}\label{ckbl:jacobian}
		(b\mapsto Y_b(t))_\#(\mathbf 1_E\,db)
		=\mathbf 1_E(z)\rho_j(te_j+z)\,dz.
	\end{equation}
	Thus for \(x=te_j+y\in Q\) and all sufficiently small \(\delta\),
	\begin{equation}\label{ckbl:preimage}
		\begin{aligned}
			\bigl|\{b\in E:|Y_b(t)-y|<\delta/2\}\bigr|
			&=\int_{B^{n-1}(y,\delta/2)}\rho_j(te_j+z)\,dz\\
			&\gtrsim_n\delta^{n-1}\rho_j(x),
		\end{aligned}
	\end{equation}
	uniformly in \(x\), since \(\rho_j\) is continuous and positive on a
	compact neighbourhood of \(\overline Q\).
	
	Partition \(E\) into congruent cubes so fine that their images under
	\(b\mapsto Y_b(t)\) have diameter less than \(\delta/2\) for all
	\(t\in[0,\ell]\). For each centre \(b\), extend the arc
	\(\gamma_b(t)=te_j+Y_b(t)\), \(0\leq t\leq\ell\), along the same
	trajectory to length one. The arc has length at most \(\ell\sec\eta<1\)
	and its tangent remains in \(C_j\) throughout the extension.
	Denote the resulting family by \(\Gamma_j\).
	
	Every cube meeting the set in \eqref{ckbl:preimage} has centre \(b\)
	with \(|Y_b(t)-y|<\delta\). Each cube has volume \(|E|/|\Gamma_j|\), so
	\begin{equation}\label{ckbl:count}
		\sum_{\gamma\in\Gamma_j}\mathbf 1_{N_\delta(\gamma)}(x)
		\geq\sum_b\mathbf 1_{\{|Y_b(t)-y|<\delta\}}
		\gtrsim_n|\Gamma_j|\delta^{n-1}\rho_j(x).
	\end{equation}
	Taking the product of the \(p\)-th powers and integrating over \(Q\)
	bounds the ratio in \eqref{ckbl:ratio} from below by a dimensional
	constant times \eqref{ckbl:mass}. We may take \(\delta\) arbitrarily
	small for each fixed \(W\).
\end{proof}

\subsection{A matrix splitting construction}
\label{ckbl:matrices}

For a matrix \(M\) with nonnegative diagonal entries, write
\[
\mathcal F(M)=\left(\prod_{j=1}^n M_{jj}\right)^p.
\]
The integral in \eqref{ckbl:mass} is \(\int_Q\mathcal F(W(x))\,dx\).
We first construct a probability distribution on matrices with mean
\(I_n\) for which the average of \(\mathcal F\) is arbitrarily large.

At each step we choose a singular matrix \(B\) and split the mass
at \(M\) according to the rule
\[
\lambda\delta_M\longrightarrow
\frac{\lambda}{2}\delta_{M+B}+\frac{\lambda}{2}\delta_{M-B}.
\]
This preserves the mean. To see why we require \(B\) to be singular,
choose a unit vector \(\xi\) such that \(B^T\xi=0\). Then
\[
(M+B)^T\xi=(M-B)^T\xi.
\]
Thus we can alternate between the two matrices on parallel slabs of
equal width normal to \(\xi\). Across each interface the normal
component of every column is unchanged, so each column is divergence-free
in the sense of distributions.

Fix \(0<a<\eta/4\). For \(t=\pm a\), set
\[
A_t=\begin{pmatrix}1&-t\\ t&1\end{pmatrix}\oplus I_{n-2},
\qquad
B_t=\begin{pmatrix}1+a^2&-2t\\ 0&2\end{pmatrix}\oplus 2I_{n-2},
\]
and let \(D=\operatorname{diag}(2(1+a^2),2,4,\ldots,4)\).
One round of the construction consists of the three splittings
\[
\begin{aligned}
	I_n&\longrightarrow A_a,\ A_{-a},\\
	A_t&\longrightarrow B_t,\ 2A_t-B_t,\\
	B_t&\longrightarrow D,\ 2B_t-D.
\end{aligned}
\]
The three splitting directions are singular since
\[
(A_t-I_n)^Te_3=0,\qquad
(B_t-A_t)^T(e_1+te_2)=0,\qquad
(D-B_t)^Te_2=0.
\]
Only the first splitting requires \(n\geq3\).
The sole nonzero column of \(2A_t-B_t\) is its first column
\((1-a^2)e_1+2te_2\in C_1\), and that of \(2B_t-D\) is its second
column \(-4te_1+2e_2\in C_2\). Thus every nonzero column lies in its
prescribed cone.

Both branches reach \(D\), each with weight \(1/8\). All remaining
matrices have a zero column, so their contribution to the average of
\(\mathcal F\) vanishes. Since \(\det D=4^{n-1}(1+a^2)\), the average
after one round is
\begin{equation}\label{ckbl:gain}
	\frac14\mathcal F(D)=\frac14(\det D)^p
	=(1+a^2)^p>1=\mathcal F(I_n).
\end{equation}

We now repeat the construction at \(D\). More generally, at round
\(k+1\) we split only the mass at \(D^k\), multiplying every matrix
in the three splittings above on the right by \(D^k\).
Since \(D^k\) is positive diagonal, this preserves singularity of the
splitting directions and rescales each column without changing its
direction. After \(m\) rounds the resulting probability measure
has mean \(I_n\) and assigns mass \(4^{-m}\) to \(D^m\).

To move the zero columns into the open cones, replace each matrix
\(M\) by \((I_n+M)/2\). This sends the \(j\)-th column \(v\) to
\((e_j+v)/2\in C_j\), preserves the splitting rule and fixes \(I_n\).
The resulting measure \(\mu_m\) has mean \(I_n\) and is supported
in \(\mathcal C=C_1\times\cdots\times C_n\).
The mass at \((I_n+D^m)/2\) alone gives
\begin{equation}\label{ckbl:laminategain}
	\int\mathcal F\,d\mu_m
	\geq 4^{-m}\mathcal F\left(\frac{I_n+D^m}{2}\right)
	\geq 2^{-np}\left[\frac14(\det D)^p\right]^m
	\longrightarrow\infty
\end{equation}
by \eqref{ckbl:gain}.

\subsection{Realisation by divergence-free fields}
\label{ckbl:realise}

\begin{proof}[Proof of Proposition~\ref{ckbl:counterexample}]
	Fix a cube \(Q'\Subset Q\) and write
	\(\mu_m=\sum_{i=1}^r\lambda_i\delta_{M_i}\) with distinct \(M_i\).
	Our aim is to realise the weights \(\lambda_i\) as volume fractions
	in \(Q'\).
	
	The splitting rule in Section~\ref{ckbl:matrices} makes \(\mu_m\)
	a finite-order laminate for column-wise divergence in the sense of
	Sorella and Tione~\cite[Definition~4.4]{ST}. We can therefore apply
	their realisation theorem~\cite[Proposition~4.5]{ST}.
	For every sufficiently small \(\varepsilon>0\)
	there is a bounded matrix field \(W_\varepsilon\) on \(\mathbb R^n\)
	with divergence-free columns such that \(W_\varepsilon=I_n\)
	outside \(Q'\) and
	\begin{equation}\label{ckbl:fractions}
		\bigl|\{x\in Q':|W_\varepsilon(x)-M_i|<\varepsilon\}\bigr|
		=\lambda_i|Q'|,\qquad 1\leq i\leq r.
	\end{equation}
	For a related construction in dimension three, see
	\cite[Section~4]{CGSW}.
	
	For fixed \(m\), choose \(\varepsilon\) so small that the balls
	\(B(M_i,\varepsilon)\) are disjoint and compactly contained in
	\(\mathcal C\). Since \(\sum_i\lambda_i=1\), their preimages cover
	\(Q'\) up to a null set. Hence, by continuity of \(\mathcal F\),
	\[
	\lim_{\varepsilon\downarrow0}
	\frac1{|Q'|}\int_{Q'}\mathcal F(W_\varepsilon(x))\,dx
	=\sum_{i=1}^r\lambda_i\mathcal F(M_i)
	=\int\mathcal F\,d\mu_m.
	\]
	
	Finally, mollify \(W_\varepsilon\) at scale
	\(s<\operatorname{dist}(Q',\partial Q)\). The resulting smooth field
	satisfies \eqref{ckbl:fields} since convolution commutes with
	divergence and \(\mathcal C\) is convex. For fixed \(m,\varepsilon\),
	the integral over \(Q'\) converges to that of \(W_\varepsilon\) as
	\(s\downarrow0\) by dominated convergence. By \eqref{ckbl:laminategain},
	we can therefore make \eqref{ckbl:mass} arbitrarily large.
	Lemma~\ref{ckbl:flow} completes the proof.
\end{proof}

\section*{Origin of the work and AI usage}

This work grew out of an effort for further applications of the ideas in
OpenAI's proof of local smoothing for the Euclidean wave equation~\cite{OAI}.
The starting point was the first author's observation between the determinant estimates in
Serre's work on compensated integrability~\cite{SerreDPT,Serre} and the
transversality condition in multilinear Kakeya. This observation led to
a proof of the endpoint multilinear Kakeya inequality without the
polynomial method. The argument was then extended naturally to establish the
endpoint curved Kakeya--Brascamp--Lieb inequality under \(C^2\) bounds.

The main results and their proofs were developed primarily through extensive
interaction with GPT-6 Pro. ChatGPT also assisted in drafting and revising
the manuscript. The authors take full responsibility for all mathematical
statements and proofs.

\section*{Acknowledgements}

\noindent The authors are grateful to the organisers and participants of the
Advanced Seminar on Harmonic Analysis at Peking University for
providing a stimulating mathematical environment.

\end{document}